\documentclass[11pt]{article}

\usepackage{amssymb,amsmath,amsthm}
\usepackage{xcolor}
\usepackage{pgfplots}
\pgfplotsset{compat=1.18}
\usepackage{todonotes}

\date{\mbox{}}

\theoremstyle{plain}
\newtheorem{theo}{Theorem}
\newtheorem{lemma}{Lemma}
\newtheorem{prop}{Proposition}
\newtheorem{cor}{Corollary}

\theoremstyle{definition}

\newtheorem{ex}{Example}

\theoremstyle{remark}
\newtheorem{rem}{Remark}

% ...

\author{Abdallah Assi \footnote{LAREMA, Angers University, 2 Bd Lavoisier, 49045 Angers Cedex 01, France.\newline Email: \texttt{assi@univ-angers.fr}}\\
Mousa Rasheed \footnote{LAREMA, Angers University, 2 Bd Lavoisier, 49045 Angers Cedex 01, France.\newline Email: \texttt{mousa.rasheed@univ-angers.fr}}\\
Wael Mahboub\footnote{Lebanese University, Department of Mathematics, Fanar, Lebanon.\newline Email: \texttt{wael.mahboub@lau.edu.lb}}
}

\begin{document}

\title{Semigroup associated with a hypersurface}
\maketitle

\begin{abstract} 

\noindent Let $\mathbb{K}$ be an algebraically closed field of characteristic zero. Given a nonzero polynomial
\[
f = y^n + a_1(\underline{x}) y^{n-1} + \dots + a_n(\underline{x}) 
\in \mathbb{K}[\underline{x}][y]=\mathbb{K}[x_1, \dots, x_e][y],
\]
we show how to associate with $f$ a subsemigroup of ${\mathbb Z}^e$. After a preparation result, followed by a birational transformation, we obtain a quasi-ordinary polynomial in ${\mathbb K}[[x_1,\dots,x_e]][y]$. Then we prove that when we go back, the roots of $f_{\infty}(\underline{x},y)=f(x_1^{-1},\dots,x_e^{-1},y)$ have their support in a translation of a line free cone. The analysis of these roots leads to a subsemigroup of ${\mathbb Z}^e$ whose generators can be calculated using the theory of approximate roots. When $e=1$, we recover the theory of curves with one place at infinity developped by S.S. Abhyankar and T.T. Moh. Thus, our results can be viewed as a generalization of this theory to higher dimensions. They also extend to a global setting local results obtained by A. Abbas and A. Assi in \cite{AA}.

\end{abstract}

\vspace{0.5em}

\section{Introduction}
Let $\mathbb{K}$ be an algebraically closed field of characteristic zero, and consider the ring $\mathbb{K}[\underline{x}][y]$ of polynomials in the variable $y$ with coefficients in the polynomial ring $\mathbb{K}[\underline{x}]$, where $\underline{x} = (x_1, \dots, x_e)$. Let
\[
f = y^n + a_1(\underline{x}) y^{n-1} + \dots + a_n(\underline{x}) 
\]
be a nonzero polynomial of $\mathbb{K}[\underline{x}][y]$, and suppose, after possibly a change of variables, that $a_1(\underline{x})=0$, and also that for all $i\in\lbrace 2,\dots,n\rbrace$, if $a_i(\underline{x})\not=0$, then ${\rm deg}(a_i(\underline{x}))<i$, where deg denotes the total degree of a multivariate polynomial. Let $f_y$ be the $y$-derivative of $f$, and let $\Delta_f(\underline{x})=\operatorname{Res}_y(f,f_y)$ be its \(y\)-discriminant, where Res stands for the resultant of two polynomials. Write 
$$
\Delta_f(\underline{x}) = \sum_{0\leq k \leq a} u_k
$$ 

\noindent where for all \( 0\leq k\leq a  \), \( u_k(\underline{x}) \) is either zero or a homogeneous polynomial of degree \( k \) in \( \underline{x} \). We say that $f$ is prepared if the largest homogeneous component is of the form $u_a = c_a x_1^{a} + u_a'$, with $c_a \neq 0$, $u_a' \in \mathbb{K}[\underline{x}]$ and $u_a'(1,0,\dots,0)=0$. Let $f_{\infty}(\underline{x},y)
    = f(x_1^{-1},\ldots, x_e^{-1}, y)$. We call $f_{\infty}$ the meromorphic polynomial associated with $f$. We show that if $f$ is prepared, then 
    
    $$
    F(\underline{x},y)=f_{\infty}(\prod_{i=1}^ex_i,\, x_2,\dots, x_e, y)
    $$
    
    \noindent  is a quasi-ordinary polynomial, i.e. $\Delta_F(\underline{x})=\operatorname{Res}_y(F,F_y)=c\underline{x}^{\underline{\alpha}}(1+u(\underline{x}))$ with $\underline{\alpha}\in{\mathbb Z}^e$, $c\not=0$, and $u(\underline{x})\in{\mathbb K}[[\underline{x}]]$ with $u(\underline{0})=0$.  We have:
    
\[
F(\underline{x},\,\prod_{i=1}^e x_i^{-1}y)
    = x_1^{-n}\ldots x_e^{-n}\, \tilde{f}(\underline{x},y),
\]
where $\tilde{f}\in{\mathbb K}[\underline{x}][y]$. We prove that $\tilde{f}$ is quasi-ordinary as a polynomial of ${\mathbb K}[[\underline{x}]][y]$, i.e. $\Delta_{\tilde{f}}(\underline{x})=\operatorname{Res}_y(\tilde{f},\tilde{f}_y)=c\underline{x}^{\underline{\alpha}}(1+u(\underline{x}))$ with $\underline{\alpha}\in{\mathbb N}^e$, $c\not=0$, and $u(\underline{x})\in{\mathbb K}[[\underline{x}]]$ with $u(\underline{0})=0$. We also prove that \(F\) is irreducible in $\mathbb{K}((\underline{x}))[y]$ if and only if
\(\tilde{f}\) is irreducible in $\mathbb{K}[[\underline{x}]][y]$.


\noindent Assume that $F$ is irreducible. In particular, $\tilde{f}$ is an irreducible quasi-ordinary polynomial of ${\mathbb K}[[\underline{x}]][y]$. Following \cite{AA}, let $\{m_1, \dots, m_h\}$ be the set of characteristic exponents of $\tilde{f}$, and let $I_e$ be the $e \times e$ identity matrix. We introduce the following sequences: 
   
\noindent $\bullet$  The $D$-sequence $(D_i)_{1 \leq i \leq h+1}$, defined by $D_1 = n^e$, and for all $i \in \{1, \dots, h\}$, $D_{i+1}$ is the gcd of the $e\times e$ minors of the matrix $[n I_e, m_1^T, \dots, m_i^T]$, where $T$ denotes the transpose of a matrix. Note that $D_{h+1}=n^{e-1}$.

\noindent $\bullet$ The  $d$-sequence $(d_i)_{1 \leq i \leq h+1}$, defined by $d_i = \frac{D_i}{D_{h+1}}$ for all $i\in\lbrace 1,\dots,h+1\}$. In particular $d_{h+1}=1$.  

\noindent $\bullet$ The $e$-sequence $(e_i)_{1 \leq i \leq h}$, defined by $e_i = \frac{D_i}{D_{i+1}} = \frac{d_i}{d_{i+1}}$ for all $i\in\{1,\cdots,h\}$. 

\noindent $\bullet$ The $r$-sequence $\{r_0^1,\dots, r_0^e, r_1, \dots, r_h\}$, where $(r_0^1, \dots, r_0^e)$ is the canonical basis of $(n\mathbb{Z})^e$,  $r_1 = m_1$, and for all $i \in \{2, \dots, h\}$,

$$
r_i = e_{i-1}r_{i-1} + m_i - m_{i-1}.
$$ 

\noindent Consider the lexicographical order, denoted $<_{lex}$, on ${\mathbb N}^e$, and let $H$ be a nonzero element of ${\mathbb K}[[\underline{x}]]$. Let $H=\sum_{i\geq l} H_i, H_l\not=0$, denote the decomposition of $H$  into homogeneous components. If $H_l=\sum_{\alpha}c_{\alpha}\underline{x}^{\alpha}$, then we set Supp$(H_l)=\lbrace \alpha|c_{\alpha}\not=0\rbrace$, and we call it the support of $H_l$. We define the order of $H$, denoted $\operatorname{O}(H)$ to be the greatest element of Supp$(H_l)$ with respect to $<_{lex}$. With this notation, the set  of $\operatorname{O}(\operatorname{Res}_y(\tilde{f},g)), g\in{\mathbb K}[[\underline{x}]][y]\setminus(\tilde{f})$ is a subsemigroup of ${\mathbb N}^e$, generated by the $\underline{r}$-sequence introduced above (see \cite{AA}, for example). Moreover, if $g_k$ denotes the $d_k$-th approximate root of $\tilde{f}$ for all $k\in\lbrace 1,\cdots,h\rbrace$, then $\operatorname{O}(\operatorname{Res}(\tilde{f},g_k))=r_k$ (see Section 4 for the definition of the approximate roots).
 
\noindent Suppose that $\tilde{f}$ is irreducible in ${\mathbb K}[[\underline{x}]][y]$. We have

$$
f_{\infty}(\underline{x},y)=x_1^{-n}\tilde{f}(x_1(\prod_{i=2}^ex_i^{-1}),x_2,\dots,x_e,x_1y),
$$
\noindent and this allows us to describe the roots of $f_{\infty}(\underline{x},y)=0$ in terms of those of $\tilde{f}$, and consequently to associate with $f_{\infty}$ (and then with $f$) a set of characteristic sequences.  More precisely, we prove in Section 6 that supports of roots of $f_{\infty}$ belong to a translation of a free cone. Then we introduce an order, denoted $\operatorname{O}_C$, on the set of elements whose supports are in the cone. We prove that the set of $\operatorname{O}_C({\rm Res}(f_{\infty},g))$, $g\in{\mathbb K}[x_1^{-1},\dots,x_e^{-1}][y]\setminus (f_{\infty})$ is a subsemigroup of ${\mathbb Z}^e$, and that it is generated by $(\bar{r}_0^i=-n\vec{u}_i)_{1\leq i\leq e}$, and $(\bar{r}_k)_{1\leq k\leq h}$, where $(\vec{u}_1,\dots,\vec{u}_e)$ denotes the canonical basis of ${\mathbb R}^e$, and for all $k\in\{1,\dots,h\}$, if $r_k=(r_k^1,\dots,r_k^e)$, then  $\bar r_k=(r_k^1-n\frac{n}{d_k},\,r_k^2-r_k^1,\dots,r_k^e-r_k^1)$. We also prove that these generators can be calculated from the equation of $f_{\infty}$ (hence of $f$), using the approximate roots of $f_{\infty}$.

\section{Preparation of Polynomials in $\mathbb{K}[\underline{x}][y]$}

\noindent Let the notations be as in Section 1 and consider the polynomial $f_{\infty}(\underline{x},y)=f(x_1^{-1},\ldots,x_e^{-1},y)$. The aim of this section is to prove that, up to an automorphism of ${\mathbb K}[\underline{x}][y]$, $f_{\infty}(\prod_{i=1}^ex_i,x_2,\cdots,x_e,y)$ is quasi-ordinary, where we recall that a nonzero polynomial $G(\underline{x},y) \in {\mathbb{K}}[x_1^{-1},\dots,x_e^{-1}][y]$  is \emph{quasi-ordinary} if
\[
\Delta_G(\underline{x}) = x_1^{n_1} \cdots x_e^{n_e} \, u(\underline{x}),
\]
with $n_1,\dots,n_e \in \mathbb{Z}$ and $u(\underline{x})$ is a unit in $\mathbb{K}[[\underline{x}]]$. Let \(\Delta_f(\underline{x})\) denote the discriminant of $f$ in \(y\).  
Write


\[
\Delta_f(\underline{x}) = \sum_{0 \le k \le a} u_k(\underline{x}),
\]
where $u_a(\underline{x})\not=0$, and for each \(0 \le k \le a\), \(u_k(\underline{x})\) is either zero or a homogeneous polynomial of degree \(k\) in \(\underline{x}\).  We say that \(f\) is \emph{prepared} if
\[
u_a(\underline{x})= c_a x_1^a + u'_a(\underline{x}),
\]
with \(c_a \in \mathbb{K}\setminus\{0\}\) and \(u'_a(\underline{x}) \in \mathbb{K}[\underline{x}]\) such that $u'_a(1,0,\dots,0) = 0.$ Next, we prove that, modulo an automorphism of ${\mathbb K}[\underline{x}]$, we can suppose that $f$ is prepared.



\begin{prop}\label{preparation}
Let $f$ be as above, and define the map \( \xi: \mathbb{K}[\underline{x}]\to \mathbb{K}[\underline{X}] \) by  
\[
\xi(x_1) = X_1 \quad\text{and}\quad  \forall i \in \{2, \dots, e\}, \quad \xi(x_i) = X_i + t_i X_1, 
\]
where \( t_2, \dots, t_{e} \) are parameters. Let $\psi: {\mathbb K}[\underline{x}][y]\to {\mathbb K}[\underline{X}][y]$ be the map defined as follows: if $H=\sum_{i=0}^mh_i(\underline{x})y^{m-i}$, then $\psi(H)=\sum_{i=0}^m\xi(h_i(\underline{x}))y^{m-i}$. For a generic choice of $t_2,\cdots,t_e$ in ${\mathbb K}$, $\psi(f)$ is a prepared polynomial.
\end{prop}  
\begin{proof} 
Write $\Delta_f = \sum_{0 \le k \le a} u_k(\underline{x})$, where $u_k(\underline{x})$ denotes the homogeneous component of $\Delta_f$ of degree $k$ for all $k \in \lbrace 0, \dots, a\rbrace$. Clearly, $\psi$ is an isomorphism, and $\Delta_{\psi(f)}=\sum_{0\leq k\leq a}v_k(\underline{X})$ where for all $k\in\lbrace 0,\cdots,a\rbrace$, $v_k(\underline{X})=u_k(X_1,X_2+t_2X_1,\dots,X_e+t_eX_1)$.

\noindent  Let $u_a=\sum_{i=1}^sc_{i}x_1^{a_1^i}\cdots x_e^{a_e^i}$ with $a_1^i+\cdots+a_e^i=a$ for all $i\in\{1,\dots,s\}$ such that $c_i\not=0$, and $(a_1^i,\dots,a_e^i)\not=(a_1^j,\dots,a_e^j)$ for all $i\not=j$. Thus
\begin{align*}
      v_a(\underline{X})&=  u_a(X_1,X_2+t_2X_1,\dots,X_e+t_eX_1)\\
    &=\sum_{i=1}^s c_iX_1^{a_1^i}\prod_{k=2}^e(X_k+t_kX_1)^{a_k^i}\\
    &=(\sum_{i=1}^sc_it_2^{a_2^i}\cdots t_e^{a_e^i})X_1^{a_1^i+\cdots+a_e^i}+v_a'=(\sum_{i=1}^sc_it_2^{a_2^i}\cdots t_e^{a_e^i})X_1^{a}+v_a',
\end{align*}
  where $v_a'$ is a homogeneous polynomial of degree $a$ and $v_a'(1,0,\dots,0)=0$. The hypotheses imply that we can choose $t_2,\dots,t_e$ such that $\sum_{i=1}^{s}c_it_2^{a_2^i}\dots t_e^{a_e^i}\not=0$. This finishes the proof.
  \end{proof}

\noindent Prepared polynomials have the following nice property.

\begin{theo} \label{qo}Let $f$ be a prepared polynomial. The polynomial $F(\underline{x},y)=f_{\infty}(\prod_{i=1}^ex_i,x_2,\dots,x_e,y)$ is quasi-ordinary.
\end{theo}
    
\begin{proof} Let $\Delta_f = \sum_{k=0}^a u_k(\underline{x})$ be the $y$-discriminant of $f$, where for all $k\in\lbrace 0,\cdots,a\rbrace$, if $u_k\not=0$, then $u_k$ is homogeneous of degree $k$. As $f$ is prepared, we have $u_a = c_a x_1^{a} + u_a'$, where $c_a \neq 0$, $u_a' \in \mathbb{K}[\underline{x}]$,  and $u_a'(1,0,\dots,0)=0$. The discriminant of $f_{\infty}(\underline{x},y)$ is given by $\Delta_{f_{\infty}}=\Delta_f(x_1^{-1},\ldots,x_e^{-1})$, whence, if $\Delta_F$ denotes  the discriminant of $F$, then  $\Delta_F=\sum_{k=0}^a w_k$, where $w_k(\underline{x}) = u_k(\prod_{i=1}^ex_i^{-1},x_2^{-1}\ldots, x_e^{-1})$ for all $k\in\lbrace 0,\ldots,a\rbrace$. Let $k\in\lbrace 0,\ldots,a\rbrace$, and suppose that $u_k\not=0$. Write

\[
u_k = \sum_{\underline{\alpha}} c_{\underline{\alpha}}  x_1^{\alpha_1} \ldots x_e^{\alpha_e} =c_kx_1^{k}+\sum_{\underline{\alpha}\neq (k,0\cdots,0)} c_{\underline{\alpha}} x_1^{\alpha_1} \cdots x_e^{\alpha_e},
\]
 with $\alpha_1+\cdots+\alpha_e=k$ for all $\alpha$ such that $c_{\alpha}\not=0$.
\noindent We have,
\begin{align*}
w_k(x)&= c_k\prod_{i=1}^ex_i^{-k}+ \sum_{\underline{\alpha} \neq (k,0,\dots,0)} c_{\underline{\alpha}}( (\prod_{i=1}^ex_i)^{-\alpha_1})x_2^{-\alpha_2}\dots x_e^{-\alpha_e}\\
&= \prod_{i=1}^ex_i^{-k}\left[c_k + \sum_{\underline{\alpha} \neq (k,0,\dots,0)} c_{\underline{\alpha}} x_1^{k-\alpha_1}\prod_{j=2}^ex_j^{k-(\alpha_1+\alpha_j)}\right]
\end{align*}
with $k-\alpha_1>0$ and $k-(\alpha_1+\alpha_i)\geq 0$  for all $i\in\{2,\dots,e\}$. If we set $$\varepsilon_k = \sum_{\underline{\alpha} \neq (k,0,\ldots,0)} c_{\underline{\alpha}} x_1^{k - \alpha_1}\prod_{j=2}^ex_j^{k-(\alpha_1+\alpha_j)},$$ 
then $\varepsilon_k(0, \ldots, 0) = 0$. Moreover, 
$w_a(x) = \prod_{i=1}^ex_i^{-a} \left[c_a + \varepsilon_a\right]$, where $c_a\not= 0$. Whence,
\begin{align*}
    \Delta_{F} &=w_a + \sum_{k=0}^{a-1} w_k  = \prod_{i=1}^ex_i^{-a} \left[c_a + \varepsilon_a + \sum_{0\leq k<a} (c_k+\varepsilon_k)\prod_{i=1}^ex_i^{a-k} \right].
\end{align*}

Let $\delta =\sum_{k=0}^{a-1}(c_k+\varepsilon_k)\prod_{i=1}^ex_i^{a-k}$. As $a-k>0$, $\delta(\underline{0}) = 0$. Let $\mu = \varepsilon_a + \delta$. We have $\Delta_{F} = (c_a + \mu)\prod_{i=1}^ex_i^{-a}$, where $\mu (\underline{0})= 0$. As $c_a\not=0$, we deduce that  $F$ is a quasi-ordinary polynomial.
\end{proof}
\section{From $F$ to $\tilde{f}$}

\noindent Let the notations be as in Sections 1 and 2; in particular, \( f(\underline{x},y)= y^n+a_2(\underline{x})y^{n-2}+\dots +a_n(\underline{x}) \) is a nonzero polynomial in \( \mathbb{K}[\underline{x}][y] \) with ${\rm deg}(a_i(\underline{x}))<i$ 
for all $i$ such that $a_i(\underline{x})\not=0$. Suppose that $f$ is prepared, and let $F(\underline{x},y)$ be as in Theorem \ref{qo}. Let $\tilde{F}(\underline{x},y)=F(\underline{x},(\prod_{i=1}^ex_i^{-1})y)$, and let $i\in\lbrace 2,\ldots,n\rbrace$  such that $a_i(\underline{x})\not=0$. If $c\underline{x}^{\underline{\alpha}}y^{n-i}$ is a nonzero monomial of $f$, then $(cx_1^{-\alpha_1}\prod_{j=2}^ex_j^{-\alpha_1-\alpha_j})y^{n-i}$ is a nonzero monomial of $F$, whence 
 
 $$
 cx_1^{-\alpha_1}(\prod_{j=2}^ex_j^{-\alpha_1-\alpha_j})(\prod_{k=1}^ex_k^{-n+i})y^{n-i}=(\prod_{k=1}^ex_k^{-n})(cx_1^{i-\alpha_1}\prod_{j=2}^ex_j^{i-\alpha_1-\alpha_j})y^{n-i}
 $$ 
 
 \noindent is a nonzero monomial of $\tilde{F}$. By hypothesis, $i-{\rm deg}(a_i(\underline{x}))>0$. This implies that $i>\sum_{l=1}^e\alpha_l$. We finally get $\tilde{F}(\underline{x},y)=(\prod_{i=1}^e x_i^{-n})\tilde{f}(\underline{x},y)$ with $\tilde{f}\in{\mathbb K}[\underline{x}][y]$.
 
 \noindent Next, we shall consider $\tilde{f}$ as a polynomial in ${\mathbb K}[[\underline{x}]][y]$. We have the following.

\begin{prop} \label{irred} With the notations above, the number of irreducible components of $\tilde{F}$  in $\mathbb{K}((\underline{x}))[y]$ equals the number of irreducible components of $\tilde{f}$  in $\mathbb{K}[[\underline{x}]][y]$. In particular, $\tilde{F}$ is irreducible in $\mathbb{K}((\underline{x}))[y]$ if and only if $\tilde{f}$ is irreducible in $\mathbb{K}[[\underline{x}]][y]$.
\end{prop}
\begin{proof} As $\tilde{F}=(\prod_{i=1}^ex_i^{-n})\tilde{f}$, we have $(\prod_{i=1}^ex_i^{n})\tilde{F}=\tilde{f}$. This proves our assertion.
\end{proof}

\noindent In ${\mathbb K}((\underline{x}))[y]$, the irreducibility of ${\tilde{F}}$ is equivalent to the irreducibility of $F$. In particular, as a consequence of Proposition \ref{irred}, we get the following.

\begin{cor} \label{irr-irr}With the notations above, 
   $F$ is irreducible in $\mathbb{K}((\underline{x}))[y]$ if and only if $\tilde{f}$ is irreducible in $\mathbb{K}[[\underline{x}]][y]$. 
\end{cor}


\noindent Next, we prove that $\tilde{f}$ is quasi-ordinary. Recall that $F$ is quasi-ordinary. Let $\alpha_1,\ldots,\alpha_n$ be the set of roots of $F$ in an algebraic extension of ${\mathbb K}((\underline{x}))$. We have $F(\underline{x},y)=\prod_{k=1}^n(y-\alpha_k)
$, whence 

$$
F(\underline{x},(\prod_{i=1}^ex_i^{-1})y)=(\prod_{i=1}^ex_i^{-n})\prod_{k=1}^n(y-(\prod_{i=1}^ex_i)\alpha_k),
$$

\noindent which implies that

$$
\tilde{f}(\underline{x},y)=\prod_{k=1}^n(y-(\prod_{i=1}^ex_i)\alpha_k).
$$

\noindent We finally get the following.

\begin{lemma} With the above notations,  $\tilde{f}$ is a quasi-ordinary polynomial of ${\mathbb K}[[\underline{x}]][y]$.
\end{lemma}
\begin{proof} Denote by $\Delta_F$ (resp. $\Delta_{\tilde{f}}$) the discriminant of $F$ (resp. $\tilde{f}$) with respect to $y$. It  follows from the above calculations that $\Delta_{\tilde{f}} =x_1^{n(n-1)}\dots x_e^{n(n-1)}\Delta_F$. This finishes the proof.
\end{proof} 

\section{Semigroup associated with $\widetilde{f}$}
 \noindent Let the notations be as in the previous sections, and recall that $\tilde{f}$ is a quasi-ordinary polynomial of ${\mathbb K}[[\underline{x}]][y]$. Suppose that $\tilde{f}$ is irreducible in ${\mathbb K}[[\underline{x}]][y]$. Let $\underline{t}=(t_1,\dots,t_e)$, and set $x_i=t_i^n$ for all $i\in\lbrace 1,\dots,e\rbrace$. It follows from the Abhyankar-Jung Theorem that
 
 $$
 \tilde{f}(t_1^n,\dots,t_e^n,y)=\prod_{i=1}^n(y-y_i(\underline{t}))
 $$
 
 \noindent with $y_1(\underline{t})\in{\mathbb K}[[\underline{t}]]$, and for all $i\geq 2$, $y_i(\underline{t})=y_1(w^i_1t_1,\dots,w^i_et_e)$ for some $n$-th roots of unity $w^i_1,\dots,w^i_e$ in ${\mathbb K}$. In the following, we shall introduce the notion of characteristic sequences of $\tilde{f}$ (see \cite{Lipman}, for example). Write $y_1(\underline{t})=\sum_{p} c_p t_1^{p_1}\dots t_e^{p_e}$, and define the support of $y_1$, denoted Supp$(y_1)$, to be the set of $p$ such that $c_p\not=0$. Clearly, Supp$(y_i)={\rm Supp}(y_1)$ for all $i\geq 2$. We denote this set by Supp$(\tilde{f})$. Given $i\not= j$, as $y_i-y_j$ divides $\Delta_{\tilde{f}}(t_1^n,\ldots,t_e^n$), we have $y_i-y_j=\underline{t}^{M_{ij}}u_{ij}(\underline{t})$, with $M_{ij}\in{\mathbb N}^e$, and $u_{ij}$ is a unit in ${\mathbb K}[[\underline{t}]]$. Moreover, we can arrange the set $\lbrace m_1,\cdots,m_h\rbrace$ of $M_{ij}, i\not=j$, such that $m_1<m_2<\cdots <m_h$, where $<$ means $<$ coordinate-wise. The set $\lbrace m_1,\ldots,m_h\rbrace$ is said to be the set of characteristic exponents of $\tilde{f}$.

\noindent  Let $I_e$ be the $e\times e$ identity matrix. We define the following sequences, called the characteristic sequences associated with $\tilde{f}$, as follows.

\noindent $\bullet$ The $\underline{D}$-sequence $(D_i)_{1\leq i\leq h+1}$, where $D_{1}=n^{e}$, and for all $i\in\{1,\dots,h\}$,  $D_{i+1}$ is the ${\rm gcd}$ of the $e\times e$ minors of the $e\times (e+i)$ matrix $(nI_{e},m_{1}^{T},\dots,m_{i}^{T})$.\\
$\bullet$ The $\underline{d}$-sequence $\{d_{i}\}_{1\leq i\leq h+1}$, where $d_{i}=\frac{D_{i}}{D_{h+1}}$ for all $i\in\{1,\dots,h+1\}$.\\
$\bullet$ The $\underline{e}$-sequence $\{e_{i}\}_{1\leq i\leq h}$, where  $e_{i}=\frac{D_{i}}{D_{i+1}}=\frac{d_{i}}{d_{i+1}}$ for all $i\in\{1,\dots,h\}$.\\
$\bullet$ The $\underline{r}$-sequence $\{r_{0}^{1},\dots,r_{0}^{e},r_{1},\dots,r_{h}\}$, where $(r_{0}^{1},\dots,r_{0}^{e})$ is the canonical basis of $(n\mathbb{Z})^{e}$, $r_{1}=m_{1}$, and for all $i\in\{2,\dots,h\}$,  $r_{i}=e_{i-1}r_{i-1}+m_{i}-m_{i-1}$. 

\noindent  Let $G_0=({n\mathbb Z})^e$ and let $G_i= (n{\mathbb
Z})^e+\sum_{j=1}^im_j{\mathbb Z}$ for all $1\leq i\leq h$. Then $e_i$
is the index of the lattice $G_{i-1}$ in $G_i$, and
$n=\prod_{i=1}^he_i$, in particular $D_{h+1}=n^{e-1}$, and consequently
 $d_1=n$ and $d_{h+1}=1$. The $\underline{d}$-sequence
 is also called the gcd-sequence associated
with $\tilde{f}$.
 
\noindent The $\underline{r}$-sequence generates the semigroup associated with $\tilde{f}$, defined in the following way: let, as in the introduction, $<_{lex}$ be the lexicographical order on ${\mathbb N}^e$. Let $H$ be a non zero element of ${\mathbb K}[[\underline{x}]]$, and let $H=\sum_{k\geq l}H_k, H_l\not=0$ be the decomposition of $H$ into homogeneous components. Let $H_l=\sum_{\alpha} a_{\alpha}\underline{x}^{\alpha}$. The order of $H$ is defined to be the greatest  element of $\{\alpha|a_{\alpha}\not=0\}$ with respect to $<_{lex}$. We denote it by $\operatorname{O}(H)$. Let $g$ be a nonzero element of ${\mathbb K}[[\underline{x}]][y]$. We set $\operatorname{O}(\tilde{f},g)={\operatorname{O}}({\rm Res}_y(\tilde{f},g))$, where ${\rm Res}_y(\tilde{f},g)$ denotes the $y$-resultant of $\tilde{f}$ with $g$. The set 

$$
\Gamma_0(\tilde{f})=\lbrace \operatorname{O}(\tilde{f},g)|g\in{\mathbb K}[[\underline{x}]][y]\setminus(\tilde{f})\rbrace
$$

\noindent is a subsemigroup of ${\mathbb N}^e$, and it is  generated by $(r_0^1,\dots,r_0^e,r_1,\dots,r_h)$. We write $\Gamma_0(\tilde{f})=\langle r_0^1,\dots,r_0^e,r_1,$\\$\dots,r_h\rangle$.  Moreover, $\Gamma_0(\tilde{f})$  is a free affine semigroup with respect to the above arrangement, i.e. $e_kr_k\in \langle r_0^1,\dots,r_0^e,r_1,\dots,r_{k-1}\rangle$ for all $k\in\{1,\dots,h\}$, and $e_k$ is the smallest integer with this property. It is worth pointing out that this set can be obtained from the equation of $\tilde{f}$ in a constructive way by using the notion of approximate roots: let $d$ be a divisor of $n$, and let $g$ be a monic polynomial of degree $\dfrac{n}{d}$. Write $\tilde{f}=g^d+a_1(\underline{x},y)g^{d-1}+\ldots+ a_d(\underline{x},y)$, where ${\rm deg}_ya_i(\underline{x},y)<\dfrac{n}{d}$ for all $i$ such that $a_i(\underline{x},y)\not=0$. We say that $g$ is a $d$-th approximate root of $\tilde{f}$ if $a_1=0$. It is well known (see \cite{Abyankar1}) that a $d$-th approximate root exists, and it is unique. We denote it by ${\rm App}(\tilde{f},d)$.  With these notations, we have the following.
\begin{prop}\label{app-formelle} (See \cite{A.Assi1} for example) $\operatorname{O}(\tilde{f}, {\rm App}(\tilde{f},d_k))=r_k$ for all $k\in\lbrace 1,\ldots,h\rbrace$. In particular, we obtain an algorithm for the calculation of the ${\underline{m}}$-sequence without calculating a parametrization of $\tilde{f}$.
    
\end{prop}

\noindent Next, we shall recall two technical results needed later in the paper (see \cite{A.Assi3}, Section 2. for the proof).
\begin{prop} \label{m-r} Let the notations be as above. We have the following.

1. Let $\tilde{D}_1=n^e$, and for all $k\geq 1$, let $\tilde{D}_{k+1}$ be the gcd of the $e\times e$ minors of the matrix $[nI_e,r_1^T,\ldots,r_k^T]$. For all $k\in\lbrace 1,\ldots,h+1\rbrace$  $\tilde{D}_k=D_k$.

2. Let $B=\lbrace (\underline{a}_0,\underline{a})=(a_0^1,\ldots,a_0^e,a_1,\ldots,a_h)\in{\mathbb N}^e\times {\mathbb N}^h|\forall k\geq 1, a_k<e_k\rbrace$. For all $(\underline{a}_0,\underline{a}),(\underline{b}_0,\underline{b})\in B$, if 
     $$
\sum_{i=1}^ea_0^ir_0^i+\sum_{j=1}^ha_jr_j=\sum_{i=1}^eb_0^ir_0^i+\sum_{j=1}^hb_jr_j,
     $$

 \noindent then $(\underline{a}_0,\underline{a})=(\underline{b}_0,\underline{b})$.
    
\end{prop}


    

 \begin{ex} \label{two}1. Let $\tilde{f}=  y^4 + (x_1x_2-x_2^2)y^2 + x_2-x_1x_2$. The calculation of the $y$-discriminant shows that $\tilde{f}$ is quasi-ordinary. On the other hand, by the criterion given in \cite{A.Assi1}, 
 $\tilde{f}$ is irreducible. We have $r_0^1=(4,0),r_0^2=(0,4), r_1=\operatorname{O}(\tilde{f},y)=(0,1)$, whence $\underline{d}=(4,1)$.

 2. Let $\tilde{f}=(y^3-x_1x_2-x_1^2x_2)^2-x_1^4x_2^4y$. Then $\tilde{f}$ is quasi-ordinary, and the algorithm given in \cite{A.Assi1} shows that $\tilde{f}$ is irreducible. Moreover we have $r_0^1=(6,0), r_0^2=(0,6), r_1=\operatorname{O}(\tilde{f},y={\rm App}(\tilde{f},6))=(2,2)$, $d_1=6$ and $d_2=2$. We have ${\rm App}(\tilde{f},d_2)=y^3-x_1x_2-x_1^2x_2$, whence $r_2=\operatorname{O}(\tilde{f},y^3-x_1x_2-x_1^2x_2)=(13,13)$, and $d_3=1$. It follows that $\underline{m}=((2,2),(9,9))$, and $\underline{e}=(3,2)$.




    
    \end{ex}

\section{Back to $f$}\label{Back to $f$}

\noindent Let the notations be as in sections 1 to 4, and suppose that $\tilde{f}$ is irreducible in ${\mathbb{K}}[[\underline{x}]][y]$. Let, with the notations of section 3, ${\rm Root}(F)=\lbrace \alpha_1,\ldots,\alpha_n\rbrace$, where Root denotes the set of roots. We have ${\rm Root}(\tilde{f})=\lbrace \beta_1,\ldots,\beta_n\rbrace$ with  $\beta_i=(\prod_{k=1}^ex_k)\alpha_i$ for all $i$. On the other hand, as $F(\underline{x},y)=f_{\infty}(\prod_{i=1}^ex_i,x_2,\ldots,x_e,y)$, we have $f_{\infty}(\underline{x},y)=F(x_1(\prod_{i=2}^ex_i^{-1}),x_2,\ldots,x_e,y)$, whence 

$$
f_{\infty}(\underline{x},y)=\prod_{k=1}^n(y-\alpha_k(x_1(\prod_{i=2}^ex_i^{-1}),x_2,\ldots,x_e))
$$

$$
\hskip 0.3cm \quad \quad\quad =\prod_{k=1}^n(y-x_1^{-1}\beta_k(x_1(\prod_{i=2}^ex_i^{-1}),x_2,\ldots,x_e)).
$$

\noindent Let, with the notations of section 4, $x_1=t_1^n,\dots,x_e=t_e^n$, and let $\beta_1(t_1^n,\cdots,t_e^n)=\sum_pc_pt_1^{p_1}\ldots t_e^{p_e}$. For all $i\geq 2, \beta_i=\beta_1(w_1^it_1,\ldots,w_e^it_e)$ for some $n$-th roots of unity $w_1^i,\ldots,w_e^i$ in ${\mathbb K}$. Consequently, if we set $\gamma_i(\underline{x})=x_1^{-1}\beta_i(x_1(\prod_{j=2}^ex_j^{-1}),x_2,\ldots,x_e)$, then 

$$
\gamma_1(t_1^n,\ldots,t_e^n)= t_1^{-n}\sum_p c_pt_1^{p_1}(\prod_{j=2}^et_j^{-p_1})(\prod_{k=2}^et_k^{p_k})
=t_1^{-n}\sum_p c_pt_1^{p_1}(\prod_{j=2}^et_j^{p_j-p_1}).
$$

\noindent Whence, we obtain the following.

\begin{itemize}
    \item ${\rm Supp}(\beta_i)={\rm Supp}(\beta_1)$ for all $i\in\lbrace 2,\ldots,n\rbrace$. 
    
    \item ${\rm Supp}(\gamma_1)=\lbrace (p_1-n,p_2-p_1,\cdots,p_e-p_1)|(p_1,\ldots,p_e)\in{\rm Supp}(\beta_i)\rbrace$. Moreover, this set does not depend on the choice of the root $\gamma_1$. We denote it by  $\operatorname{Supp}(f_{\infty})$.

    \item Let $C=\lbrace (a_1,\ldots,a_e)\in {\mathbb R}^e|a_1\geq 0,a_1+a_2\geq 0,\ldots,a_1+a_e\geq 0\rbrace$, then $C$ is a rational convex cone which is a line-free cone,  i.e.  $\forall v\in C-\{0\}$, $-v\notin C$. Moreover, ${\operatorname{Supp}}(f_{\infty})\subset C-\lbrace (n,0\ldots,0)\}=\{u-(n,0,\dots,0)|u\in C\}$.

    \begin{tikzpicture}
    \draw [thin, gray, ->] (0,-1) -- (0,2.5)  
    node [above, black] {$t_2$};  
    \draw [thin, gray, ->] (-1,0) -- (4,0)   
    node [right, black] {$t_1$}; 
    \draw [thin, gray] (-0.5,2.5) -- (-0.5,0)
    node [below, black] {$-n$};
    \draw [draw=black, thick] (0,0) -- (2,-2); 
     \draw [draw=black, thick] (1,-1) -- (3,1);
     \draw [draw=black, thick] (1.5,-1.5) --(3.5,0.5);
     \draw [draw=black, thick] (0.5,-0.5) --(2.5,1.5);
      \draw [draw=black, thick] (0,2) --(1,3);
      \draw [draw=black, thick] (0,1) --(1.5,2.5);
   \draw [draw=black, thick] (0,0) --(2,2);  
    \draw [thin, gray] (-0.5,0) -- (1.5,-2);
\end{tikzpicture}
\end{itemize}

\noindent We consider the following total ordering on $(-n,0\dots,0)+(C\cap {\mathbb Z}^e$): $\underline{a}=(a_1,a_2,\ldots,a_e)<_C\underline{b}=(b_1,b_2,\ldots,b_e)$ if and only if $(a_1,a_2+a_1,\ldots,a_e+a_1)<_{\rm diag} (b_1,b_2+b_1,\ldots,b_e+b_1)$, where $<_{\rm diag}$ denotes the diagonal order. The construction above can be formalized in this way: Let $T_1$ be the linear transformation of ${\mathbb Z}^e$ whose matrix is


$A=\begin{bmatrix}
1 & 0 & 0&...&0\\
-1 & 1 & 0&...&0\\
-1 & 0 & 1&...&0\\
...&...&...&...&..\\
-1& 0 &0&...&1
\end{bmatrix}$

\noindent and let $T_2:{\mathbb Z}^e\to{\mathbb Z}^e$ be the translation by the vector $\vec{v}=(-n,0,\ldots,0)$. If $\tilde{M}=\underline{t}^p$ is a monomial of ${\rm Supp}(\tilde{f})$ then $M=\underline{t}^{T_2\circ T_1(p)}=\underline{t}^{T_1(p)+\vec{v}}$ is a monomial of ${\rm Supp}(f_{\infty})$.

\noindent Let the notations be as in Section 4. In particular, $\lbrace m_1,m_2,\ldots,m_h\rbrace$ is the set of characteristic exponents of $\tilde{f}$, $G_0=(n{\mathbb Z})^e$, and $G_i=G_0+\sum_{j=1}^im_j{\mathbb Z}$ for all $1\leq i\leq h$. Set $T=T_2\circ T_1$. As $A\in {\rm GL}_e({\mathbb Z})$, $T$ is bijective.  In particular, we get the following proposition, whose proof is left as an exercise.

\begin{prop} i) ${\rm Supp}(f_{\infty})=T({\rm Supp}(\tilde{f}))$.

ii) For all $i\not=j$, $\gamma_i-\gamma_j=c_{ij}\underline{t}^{T(M_{ij})}(1+v_{ij})$ with $c_{ij}\in{\mathbb K}^*$, and $0<_C\underline{a}$ for all $\underline{a}\in{\rm Supp}(v_{ij})$. In particular, the set of characteristic exponents of $f_{\infty}$, defined as the set of $T(M_{ij})$, $i\not=j$, is given by $\lbrace T(m_1),\ldots,T(m_h)\rbrace$. It is worth noticing here that the used order is $\operatorname{O}_C$, which is compatible with the structure of $C$, in particular $\underline{0}<_{O_C} \alpha$ for all $\alpha\not={\underline{0}}$ in $C$. In particular, for all $i\in\{1,\dots,h-1\}$, $T(m_{i+1})-T(m_i)=T_1(m_{i+1}-m_i)\in C\setminus\{\underline{0}\}$, and $T(m_1)<_CT(m_2)<_C\cdots<_CT(m_h)$.

iii) For all $i\in\{0,\ldots,h\}$, let $\bar{G_i}=T(G_i)$. We have $\bar{G_0}=(n{\mathbb Z})^e$, and $\bar{G_0}\subset \bar{G_1}\subset \ldots \subset \bar{G_h}$. It is worth mentioning that for all $i\in\{1,\dots,h\}$, $\bar{G}_i$  is the translation by the vector $\vec{v}$ of $T_1(G_i)$.


iv) Let $\bar{D}_{1}=n^{e}$, and for all $i\in\{1,\dots,h\}$,  let $\bar{D}_{i+1}$ be the ${\rm gcd}$ of the $e\times e$ minors of the $e\times (e+i)$ matrix $(nI_{e},T(m_{1})^{T},\dots,T(m_{i})^{T})$. We have $\bar{D}_i=D_i$ for all $i\in\{1,\dots,h+1\}$. In particular, the $\underline{D}$-sequence, $\underline{d}$-sequence, and $\underline{e}$-sequence associated with  $f_{\infty}$ coincide with those of $\tilde{f}$.

\end{prop}

\begin{ex}\label{ex1} Let $f(x_1,x_2,y)=(y^3-x_1x_2)^2-x_1y$. The discriminant of $f$ with respect to $y$ is given by $\Delta_f(x_1,x_2)=-46656x_1^8x_2^5-3125x_1^6$, whence $f$ is not prepared. Modulo the automorphism $\xi(x_1)=x_1,\xi(x_2)=x_1+x_2$ of Proposition \ref{preparation}, we may suppose that $f=(y^3-x_1^2-x_1x_2)^2-x_1y$. With the notations above we have 
$F(x_1,x_2,y)=(y^3-x_1^{-2}x_2^{-2}-x_1^{-1}x_2^{-2})^2-x_1^{-1}x_2^{-1}y$, and 

$$
\tilde{f}=(y^3-x_1x_2-x_1^2x_2)^2-x_1^4x_2^4y.
$$

\noindent The calculation of the characteristic sequences associated with irreducible $\tilde{f}$ gives the following (see Examples \ref{two}, part 2).

$\bullet$  The $\underline{r}$-sequence: $r_0^1=(6,0),r_0^2=(0,6), r_1=(2,2),r_2=(13,13)$.

$\bullet$ The $\underline{m}$-sequence: $m_1=(2,2), m_2=(9,9)$.

$\bullet$ The $\underline{d}$-sequence: $d_1=6,d_2=2,d_3=1$.

$\bullet$ The $\underline{e}$-sequence: $e_1=3,e_2=2$.

\noindent It follows that $\bar{m}_1=(2,0)-(6,0)=(-4,0), \bar{m}_2=(9,0)-(6,0)=(3,0)$, and also that $\bar{r}_0^1=(-6,0),\bar{r}_0^2=(0,-6), \bar{r}_1=(-4,0), \bar{r}_2=(-5,0)$.
    
\end{ex}

\section{Semigroups Associated with a prepared Polynomial} 

Let the notations be as in the above sections, and recall that \( f(\underline{x},y)= y^n+a_2(\underline{x})y^{n-2}+\dots +a_n(\underline{x}) \) is a nonzero prepared polynomial in \( \mathbb{K}[\underline{x}][y] \) with ${\rm deg}(a_i(\underline{x}))<i$ for all $i$ such that $a_i(\underline{x})\not=0$, and that $F=f_{\infty}(\prod_{i=1}^ex_i,x_2,\dots,x_e,y)$, where $f_{\infty}$ is the meromorphic polynomial associated with $f$. Moreover, $\tilde{f}(\underline{x},y)=(\prod_{i=1}^ex_i)^nF(\underline{x},(\prod_{i=1}^ex_i^{-1})y)$, and \(F\), $\tilde{f}$ are quasi-ordinary polynomials. We shall suppose that $\tilde{f}$ is irreducible, and we shall consider the set of characteristic sequences of $\tilde{f}$ as introduced in section 4. Easy calculations show that
$$
f_{\infty}(x_1,\ldots,x_e,y)=x_1^{-n}\tilde{f}(x_1(\prod_{i=2}^ex_i^{-1}),x_2,\ldots,x_e,x_1y).
$$
Let $(\vec{u}_1,\ldots,\vec{u}_e)$ denote the canonical basis of ${\mathbb R}^e$. In particular, $T(a)=T_1(a)-n\vec{u}_1$.  Given a nonzero element $H$ of ${\mathbb K}[x_1^{-1},\dots,x_e^{-1}]$, we denote by $\operatorname{O}_C(H)$ the smallest element of ${\rm Supp}(H)$ with respect to $<_C$. Note that $\operatorname{O}_C(H)\in -{\mathbb N}^e$. Given a nonzero element $g\in{\mathbb K}[x_1^{-1},\dots,x_e^{-1}][y]$, we set $\operatorname{O}_C(f_{\infty},g)=\operatorname{O}_C({\rm Res}(f_{\infty},g))$. We have the following.


\begin{prop} \label{r-sequence}
Let $k\in\lbrace 1,\ldots,h\rbrace$, and let  $g_{\infty,k}={\rm App}(f_{\infty},d_k)$ (resp. $\tilde{g}_k={\rm App}(\tilde{f},d_k)$). With these notations, the following holds.
  
  \begin{itemize} 
  \item  $g_{\infty,k}(\underline{x}, y) =x_1^{-\frac{n}{d_k}}\tilde{g}_k(x_1\prod_{i=2}^e x_i^{-1},x_2,\dots,x_e,x_1y)$. In particular, ${\operatorname{deg}}_yg_{\infty,k}=\dfrac{n}{d_k}$.

  \item Let $\operatorname{O}_C(f_{\infty},g_{\infty,k})=\bar{r}_k$, and write $r_k=(r_k^1,\ldots,r_k^e)$ for all  $k\geq 1$. We have $\bar{r}_k=(r_k^1-n\dfrac{n}{d_k},r_k^2-r_k^1,\ldots,r_k^e-r_k^1)=T_1(r_k)-n\dfrac{n}{d_k}\vec{u}_1$.
  
  \end{itemize}
\end{prop}

\begin{proof} It follows from the above section that $f_{\infty}(\underline{x},x_1^{-1}y)=x_1^{-n}\tilde{f}(x_1\prod_{i=2}^ex_i^{-1},x_2,\ldots,x_e,y)$, whence the first point is obvious. To prove the second point, let $\beta(\underline{x})$ be a root of $\tilde{f}$: there exists $c\not=0$ such that $\tilde{g}_k(\underline{x},\beta)=c\underline{x}^{\dfrac{r_k}{n}}+$ terms of higher degree. 
On the other hand, $\gamma(\underline{x})=x_1^{-1}\beta(x_1(\prod_{i=2}^ex_i^{-1}),x_2,\ldots,x_e)$, whence, 

$$
x_1^{-\frac{n}{d_k}}\tilde{g}_{k}(x_1\prod_{i=2}^ex_i^{-1},x_2,\dots,x_e,\beta(x_1(\prod_{i=2}^ex_i^{-1}),x_2,\dots,x_e))=cx_1^{\dfrac{r_k^1}{n}-\dfrac{n}{d_k}}\prod_{i=2}^ex_i^{\dfrac{r_k^i}{n}-\dfrac{r_k^1}{n}}+{\rm terms~ of~ higher}
$$
\noindent degree with respect to $<_{C}$. This proves our assertion
\end{proof}

 \noindent The set of $\operatorname{O}_C(f_{\infty}, g)$, $g\in {\mathbb K}[x_1^{-1},\dots,x_e^{-1}][y]\setminus (f_{\infty})$ is a semigroup of $(-\mathbb{N}^e)$. We denote it by $\Gamma(f_{\infty})$, and we call it the \emph{semigroup associated with $f_{\infty}$}. Next, we shall prove that $\Gamma(f_{\infty})$ is generated by  $\bar{r}_0^1=-n\vec{u}_1,\ldots,\bar{r}_0^e=-n\vec{u}_e, \bar{r}_1,\ldots,\bar{r}_h$. Set, for all $i\in\{1,\dots,h\}, T(m_i)=\bar{m}_i$. We shall need the following technical result.
 
 \begin{lemma} \label{bar(r)} With the above notations, we have the following:

 \begin{enumerate}
     
     \item $\bar{r}_1=\bar{m}_1$, and for all $k\in \{1,\dots,h-1\}$, $\bar{r}_{k+1}=e_k\bar{r}_k+\bar{m}_{k+1}-\bar{m}_k$.

     \item For all $k\in\{1,\dots,h\}$, $\bar{D}_{k+1}$ 
     is also the gcd of the minors of the matrix $[nI_e,\bar{r}_1^T,\dots,\bar{r}_k^T]$.
     \item Let, as in Proposition \ref{m-r}, $B=\lbrace (\underline{a}_0,\underline{a})=(a_0^1,\ldots,a_0^e,a_1,\ldots,a_h)\in{\mathbb N}^e\times {\mathbb N}^h|\forall k\geq 1, a_k<e_k\rbrace$. For all $(\underline{a}_0,\underline{a}),(\underline{b}_0,\underline{b})\in B$, if 
     $$
\sum_{i=1}^ea_0^i\bar{r}_0^i+\sum_{j=1}^ha_j\bar{r}_j=\sum_{i=1}^eb_0^i\bar{r}_0^i+\sum_{j=1}^hb_j\bar{r}_j,
     $$

     \noindent then $(\underline{a}_0,\underline{a})=(\underline{b}_0,\underline{b})$. 
 \end{enumerate}

 \end{lemma}
 
 \begin{proof} 1. Let $k\in\{1,\dots,h-1\}$. We have $\bar{r}_k=T_1(r_k)-n\dfrac{n}{d_k}\vec{u}_1$. Moreover, $e_k=\dfrac{d_k}{d_{k+1}}$, and $\bar{m}_{k+1}-\bar{m}_k=T(m_{k+1})-T(m_k)=T_1(m_{k+1}-m_k)$. Hence
$$
e_k\bar{r}_k+\bar{m}_{k+1}-\bar{m}_k=\dfrac{d_k}{d_{k+1}}\Big(T_1(r_k)-n\dfrac{n}{d_k}\vec{u}_1\Big)+T_1(m_{k+1}-m_k)
$$
$$
=T_1(e_kr_k+m_{k+1}-m_k)-n\dfrac{n}{d_{k+1}}\vec{u}_1=T_1(r_{k+1})-n\dfrac{n}{d_{k+1}}\vec{u}_1=\bar{r}_{k+1}.
$$

\noindent 2. For all $k\geq 1$, $\bar{r}_{k+1}=T_1(r_{k+1})-n\dfrac{n}{d_{k+1}}\vec{u}_1$, whence the result is a direct consequence of part 1. of Proposition \ref{m-r}.

\noindent 3. The proof is similar to the proof of part 2. of Proposition \ref{m-r}.
 \end{proof}

    \begin{prop} $\Gamma(f_{\infty})$ is generated by $\bar{r}_0^1=-n\vec{u}_1,\ldots,\bar{r}_0^e=-n\vec{u}_e, \bar{r}_1,\ldots,\bar{r}_h$.  
    
    \end{prop} 

    \begin{proof}Let $g$ be a non zero element of ${\mathbb{K}[x_1^{-1},\ldots,x_e^{-1}][y]}$, and let $g_{\infty,k}={\rm App}(f_{\infty},d_k)$ for all $k\in\lbrace 1,\ldots,h\rbrace$. It follows from \cite{Abyankar1} that $g$ can be uniquely written as:

    $$
    g=\sum_{\theta\in{\mathbb N}^{h+1}} c_{\theta}(\underline{x})g_{\infty,1}^{\theta_1}\dots g_{\infty,h}^{\theta_h}f_{\infty}^{\theta_{h+1}},
    $$
    
        \noindent where $\theta_{h+1}\in{\mathbb N}$, and for all $k\in\lbrace 1,\ldots,h\rbrace$, $0\leq \theta_k<\dfrac{d_k}{d_{k+1}}=e_k$. Clearly, for all $\theta$ and $c_{\theta}(\underline{x})\not=0$, if $\theta_{h+1}=0$, then $\operatorname{O}_C(f_{\infty}, c_{\theta}(\underline{x})g_{\infty,1}^{\theta_1}\ldots g_{\infty,h}^{\theta_h})=\operatorname{O}_C(f_{\infty}, c_{\theta}(\underline{x}))+\sum_{i=1}^h\theta_i\bar{r}_i=\sum_{i=1}^e\theta_0^i\bar{r}_0^i+\sum_{j=1}^h\theta_j\bar{r}_j$ for some $\theta_0^1,\ldots,\theta_0^e\in{\mathbb N}$. Moreover, $f_{\infty}$ divides $g$ in ${\mathbb K}[x_1^{-1},\ldots,x_e^{-1}][y]$ if and only if $\theta_{h+1}>0$ for all $\underline{\theta}$ such that $c_{\theta}\not=0$. Suppose that $f_{\infty}$  does not divide $g$. It remains to prove that if $\sum_{i=1}^ea_0^i\bar{r}_0^i+\sum_{j=1}^ha_j\bar{r}_j=\sum_{i=1}^eb_0^i\bar{r}_0^i+\sum_{j=1}^hb_j\bar{r}_j$  for some $a,b$ such that $c_a(\underline{x})\not=0$ and $c_b(\underline{x})\not=0$, 
 then $(\underline{a}_0,\underline{a})=(\underline{b}_0,\underline{b})$, which can be proved using a similar argument as in 3. of Lemma \ref{bar(r)}.
    \end{proof}

  \noindent The semigroup $\Gamma(f_{\infty})$ inherits properties of $\tilde{f}$, i.e., it is a free affine semigroup with respect to the arrangement $\bar{r}_0^1=-n\vec{u}_1,\ldots,\bar{r}_0^e=-n\vec{u}_e, \bar{r}_1,\ldots,\bar{r}_h$. 
  
    \noindent Let the notations be as above. Given $g\in{\mathbb K}[\underline{x}][y]$, we define the degree of Res$(f,g)$, denoted $d(f,g)$,  by 
$\operatorname{O}_C(f_{\infty},g_{\infty})$. It follows from the calculations above that $\Gamma(f)=\lbrace d(f,g)|g\in{\mathbb K}[\underline{x}][y]\setminus(f)\rbrace$ is a subsemigroup of ${\mathbb N}^e$, and also that $\Gamma(f)$ is generated by $n\vec{u_1},\ldots,n\vec{u_e},
    -\bar{r}_1,\ldots,-\bar{r}_h$. Moreover, it is free with respect to this arrangement. In particular, we have the following.

    \begin{prop} With the above notations, the generating function of $\Gamma(f)$ is given by  
    
    $$
S(f)=\sum_{s\in \Gamma(f)}{\underline{X}}^s=\dfrac{(1-\underline{X}^{e_1(-\bar{r}_1)})\dots (1-\underline{X}^{e_h(-\bar{r}_h)})}{\prod_{i=1}^h(1-\underline{X}^{-\bar{r}_i})\prod_{j=1}^{e}(1-\underline{X}^{r_0^j})}.
$$
\end{prop}
    \begin{proof} Let $G$ be the group generated by $\Gamma(f)$ in ${\mathbb Z}^e$, and let $s\in {\mathbb Z}^e$. Suppose that $s\in G$, and let $\lambda_0^1,\dots,\lambda_0^e,\lambda_1,\dots,\lambda_h\in{\mathbb Z}$ such that 
$$
s=\sum_{i=1}^e\lambda_0^ir_0^i+\sum_{j=1}^h\lambda_j(-\bar{r}_j).
$$
\noindent Let $\lambda_h=q_he_h+\lambda'_h$ with $0\leq \lambda'_h<e_h$. As $e_h(-\bar{r}_h)\in \langle r_0^1,\ldots,r_0^e,
    -\bar{r}_1,\ldots,-\bar{r}_{h-1}\rangle$, we can write 
    $$
s=\sum_{i=1}^e\lambda_0'^ir_0^i+\sum_{j=1}^h\lambda_j'(-\bar{r}_j),
    $$
   \noindent with $0\leq \lambda_h'< e_h$. Then we restart with $\lambda_{h-1}'$. Easy induction shows that we can write

   $$
s=\sum_{i=1}^e\theta_0^ir_0^i+\sum_{j=1}^h\theta_j(-\bar{r}_j),
   $$
   
 \noindent with $0\leq \theta_j<e_j$ for all $j\in\{1,\dots,h\}$, and $\theta_0^i\in\mathbb Z$ for all $i\in\{1,\dots,e\}$. Moreover, a similar argument as in part 3. of Lemma \ref{bar(r)} shows that this expression is unique. We call it the standard representation of $s$. It follows that $s\in\Gamma(f)$ if and only if $\theta_0^i\geq0$ for all $i\in\{1,\dots,e\}$. Whence

 $$
 S(f)=(\prod_{j=1}^e\sum_{l\geq 0}\underline{X}^{lr_0^j})(\prod_{k=1}^h\sum_{i=0}^{e_k-1}\underline{X}^{i(-\bar{r}_k)})=\dfrac{(1-\underline{X}^{e_1(-\bar{r}_1)})\dots (1-\underline{X}^{e_h(-\bar{r}_h)})}{\prod_{i=1}^h(1-\underline{X}^{-\bar{r}_i})\prod_{j=1}^e(1-\underline{X}^{r_0^j})}.
 $$
 \noindent This finishes the proof.
    \end{proof}    

    \begin{rem} In \cite{A.Assi2}, the first author generalizes to free affine semigroups the notion of Frobenius number of a numerical semigroup. In our situation, this Frobenius vector is given by

    $$
    F(\Gamma(f))=\sum_{k=1}^{h}(e_k-1)(-\bar{r}_k)-\sum_{i=1}^er_0^i,
    $$

    \noindent which can also be read on $S(f)$.  In particular, if we denote by $\bar{C}$  the rational cone generated by $(r_0^1,\dots,r_0^e)$,
    and if Int$(\bar{C})$ denotes the topological interior of $\bar{C}$, then 
    $F(\Gamma(f))+({\rm Int}(\bar{C})\cap G)\subseteq \Gamma(f)$.
    \end{rem}

    \begin{rem}  In \cite{A.Assi1}, the first author presented an algorithm to determine
    whether a quasi-ordinary polynomial of ${\mathbb K}[[\underline{x}][y]$ is irreducible. In particular, our results are constructive.
    \end{rem}

   \begin{rem} Suppose that $e=1$. Then $F=f_{\infty}$ is quasi-ordinary. Moreover, if $\tilde{F}(x_1,y)=F(x_1,x_1^{-1}y)=x_1^{-n}\tilde{f}(x_1,y)$, then $\tilde{f}$ is the local equation of $f$ at the unique point at infinity. In particular, $\tilde{f}$ is irreducible in ${\mathbb K}[[x_1]][y]$ if and only if $f$ has one place at infinity. In this case, the entire theory, including the calculation of $\Gamma(f_{\infty})$, was developed by S.S. Abhyankar and T.T. Moh (see \cite{Abhyankar3}).
       
    \end{rem}
    
    \begin{ex} Let $f(x_1,x_2,y)=(y^3-x_1^2-x_1x_2)^2-x_1y$. It follows from Example \ref{ex1} that $\tilde{f}=(y^3-x_1x_2-x_1^2x_2)^2-x_1^4x_2^4y$, and also that  $r_0^1=(6,0),r_0^2=(0,6), r_1=(2,2),r_2=(13,13)$. Whence, $\Gamma(f_{\infty})$ is generated by $\bar{r}_0^1=(-6,0),\bar{r}_0^2=(0,-6), \bar{r}_1=T_1(r_1)-6\vec{u}_1=(2-6,2-2)=(-4,0), \bar{r}_2=T_1(r_2)-6\dfrac{6}{2}\vec{u}_1=(13,0)-(18,0)=(-5,0)$. Finally $\Gamma(f)$ is generated by $(6,0),(0,6),(4,0),(5,0)$. Note that App$(f,6)=y$, App$(f,2)=y^3-x_1^2-x_1x_2$, and $d(f,y)=(4,0)$, and $d(f,y^3-x_1^2-x_1x_2)=(5,0)$. Note also that the Frobenius vector introduced above is given by $F(\Gamma(f))=(5,0)+2(4,0)-(6,0)-(0,6)=(7,-6)$.
    \end{ex}
        


\begin{thebibliography}{9}


\bibitem{AA} A. Abbas and A. Assi, Semigroup associated with a free polynomial, Journal of Algebra, Volume 582, 15 September 2021, Pages 57-72.

\bibitem{Abyankar1} 
S.S. Abhyankar, Expansion Techniques in Algebraic Geometry, Lecture Notes of the Tata Institute Bombay,
57, (1977).

\bibitem{Abhyankar2} 
S.S. Abhyankar, On the semigroup of a meromorphic curve, Part 1, in Proceedings of International Symposium
on Algebraic Geometry, Kyoto, (1977), 240-414.

\bibitem{Abhyankar3} 
S.S. Abhyankar, T.T. Moh, Newton-Puiseux expansion and generalized Tschirnhausen transformation. I, II. J. Reine Angew. Math. 260 (1973), 47–-83 and  261 (1973), 29–-54.

\bibitem{Abhyankar4} 
S.S. Abhyankar, Approximate Roots of Polynomials and Special Cases of the Epimorphism Theorem. Preprint, Purdue Univ. 1975.

\bibitem{Abhyankar5} S.S. Abhyankar, Irreducibility Criterion for Germs of Analytic Functions of Two Complex Variables, Adv.Math. 74,  (1989)  190--257.


\bibitem{A.Assi1} 
A. Assi, Irreducibility criterion for quasi-ordinary polynomials, Journal of Singularities
Volume 4 (2012), 23–-34.

\bibitem{A.Assi2} 
A. Assi, The Frobenius vector of a free affine semigroup. J. Algebra Appl. 11 (2012), no. 4, 1250065, 10 pp.

\bibitem{A.Assi3} 
A. Assi, The embedding conjecture  for quasi-ordinary hypersurfaces, JPAA
Volume 214 (2010), 1623–-1632.




\bibitem{Lipman} 
J. Lipman, Quasi-ordinary singularities of embedded surfaces, Thesis, Harvard University (1965).


\bibitem{Monforte} 
A. Monforte, M. Kauers, Formal Laurent series in several variables, Expo. Math. 31 (2013) 350–-367.



\bibitem{Mcdonald} 
J. McDonald, Fiber polytopes and fractional power series, Journal of Pure and Applied Algebra 104
(1995) 213–-233.

\bibitem{Tornero} J. M. Tornero, On Kummer extensions of the power series field, Math. Nachr. 281 (2008) 1511-1519.

\bibitem{Zurro} 
M. Zurro, The Abhyankar-Jung theorem revisited, Journal of Pure and Applied Algebra 90 (1993) 275-282. 


\end{thebibliography}
\end{document}